\documentclass[11pt]{article}
\usepackage{etoolbox}
\usepackage{graphicx}
\usepackage{amsmath,amsfonts,amssymb,graphics,amsthm}
\usepackage[hidelinks]{hyperref}
\usepackage{enumerate}
\let\mathbbm\mathbb
\usepackage{mathrsfs}

\numberwithin{equation}{section}
\newtheorem{theorem}{Theorem}[section]
\newtheorem{corollary}[theorem]{Corollary}
\newtheorem{lemma}[theorem]{Lemma}
\newtheorem{proposition}[theorem]{Proposition}

\newtheorem{remark}[theorem]{Remark}
\newtheorem{definition}[theorem]{Definition}
\theoremstyle{remark}

\def\@rst #1 #2other{#1}
\newcommand\MR[1]{\relax\ifhmode\unskip\spacefactor3000 \space\fi
  \MRhref{\expandafter\@rst #1 other}{#1}}
\newcommand{\MRhref}[2]{\href{http://www.ams.org/mathscinet-getitem?mr=#1}{MR#2}}

\def\MR#1{\href{http://www.ams.org/mathscinet-getitem?mr=#1}{MR#1}}

\newcommand{\R}{\mathbbm{R}}

\newcommand{\D}{\mathbbm{D}}
\newcommand{\C}{\mathbbm{C}}
\newcommand{\cC}{\mathcal{C}}

\newcommand{\bE}{{\bf E}}

\newcommand{\bP}{{\bf P}}
\renewcommand{\S}{\mathbbm{S}}

\newcommand{\dist}{\mathrm{dist}}

\def \eps {\varepsilon}

\newcommand{\cL}{\mathcal{L}}

\newcommand{\BL}{\mathrm{BL}}
\newcommand{\tto}{\overset{\mathcal{L}_\mathbbm{D}}{\longleftrightarrow} }

\begin{document}

\title{Malliavin-Kontsevich-Suhov measures on the disk and the crossing probability for Brownian loop soup}

\author{Gefei Cai\footnote{\url{caigefei1917@pku.edu.cn}; Beijing International Center for Mathematical Research, Peking University}\hspace{2cm}
Yifan Gao\footnote{\url{gaoyifan75@westlake.edu.cn}; Institute for Theoretical Sciences, Westlake University}}

\date{}

\maketitle

\begin{abstract}
This paper is a companion to~\cite{cg25}, where we studied the Malliavin-Kontsevich-Suhov (MKS) measure on the whole plane.
Here we study the MKS measure on the unit disk, restricted to simple loops surrounding the origin, and relate the total mass of loops that are not contained in certain domains to some observables of the Brownian loop soup.
This relation gives an alternative proof that, for each central charge \(c\in(0,1]\), the MKS measure is unique up to a multiplicative constant. 
Unexpectedly, it also yields the up-to-constants estimate for the crossing probability of the Brownian loop soup, 
improving an estimate first obtained by Jego, Lupu and Qian~\cite{jego2023crossing}.
\end{abstract}

\maketitle

\section{Introduction}
We consider the Malliavin-Kontsevich-Suhov (MKS) measure (see Definition~\ref{def:MKS} below) $\mu_\D$ on the unit disk $\D$ with central charge $c\in (0,1]$, which is an infinite measure supported on simple loops on $\D$. We then investigate the relation between $\mu_\D$ and the Brownian loop soup \cite{lawler2004brownian} on $\D$ with the corresponding intensity $\frac c2$.
An interesting relation between these two models on $\C$ has already been revealed in our previous work \cite{cg25}. 
In this paper, we focus on the models on $\D$ and provide another self-contained proof of the uniqueness of MKS measures for all $c\in (0,1]$.
Somewhat surprisingly, this also gives a new and short proof for the up-to-constants estimate of the crossing probability of the Brownian loop soup, 
improving an estimate first obtained by Jego, Lupu and Qian~\cite{jego2023crossing} (see Theorem~\ref{thm:dist-tail}).

The study of MKS measures has attracted a lot of attention recently.
Baverez and Jego~\cite{baverez2024cft} first proved uniqueness of MKS measures for all \(c\leq 1\) using CFT framework of SLE loop measures.
Later, through its relation to the Brownian loop soup, we gave a unified proof of uniqueness for generalized conformal restriction measures and MKS measures for \(0<c\leq 1\) in~\cite{cg25}.
We also refer to \cite{gordina2025infinitesimal,cai2026brownianloopcatcher,xie26} for related works.

To state our results we now introduce the MKS measure rigorously. First, let $\mu^\BL$ be the Brownian loop measure on $\C$, defined by Lawler and Werner in \cite{lawler2004brownian}. Note that $\mu^\BL$ is an infinite measure, and for any two disjoint nonpolar compact sets \(K_1, K_2 \subset \C\), the \(\mu^{\rm BL}\)-mass of loops that intersect both \(K_1\) and \(K_2\) is infinite. However, as shown in~\cite{field2013reversed}, the following \emph{normalized} Brownian loop mass
\begin{equation}\label{eq:nor-mass}
\Lambda^*(K_1, K_2) := \lim_{\varepsilon \to 0} \left( \Lambda_{\C \setminus (\varepsilon \D)}(K_1, K_2) - \log|\log\varepsilon| \right)
\end{equation}
is finite, where \(\Lambda_{\C \setminus (\varepsilon \D)}(K_1, K_2)\) denotes the \(\mu^{\rm BL}\)-mass of loops in \(\C \setminus (\varepsilon \D) = \{w : |w| \ge \varepsilon\}\) that intersect both \(K_1\) and \(K_2\).
Suppose \(\mu_\C\) is a Borel measure on the set of simple loops on \(\C\). We call \(\mu_\C\) \textit{non-trivial} if for any bounded domain \(D\) and \(\delta > 0\), its total mass on simple loops \(\ell\) with \(\ell \subset D\) and \({\rm diam}(\ell) > \delta\) is finite. Then, the MKS measure is defined as follows.

\begin{definition}[{\cite{kontsevich2007malliavin}}]\label{def:MKS}
A non-trivial measure \(\mu_\C\) on the set of simple loops on $\C$ is called a Malliavin-Kontsevich-Suhov measure if the following condition holds.
For any simply connected domain \(D \subset \C\), define \(\mu_D\) by 
\begin{equation}\label{eq:mks}
\frac{d\mu_D}{d\mu_\C}(\eta) = \mathbf{1}_{\eta \subset D} \exp\left(\frac{c}{2} \Lambda^*(\eta, \partial D)\right),
\end{equation}
where \(\Lambda^*(\eta, \partial D)\) is the normalized Brownian loop mass~\eqref{eq:nor-mass}. Then for any two conformally equivalent domains \(D\) and \(D'\), the pushforward of \(\mu_D\) under any conformal map from \(D\) to \(D'\) equals \(\mu_{D'}\). 
\end{definition}

MKS measures can be constructed by using SLE loops~\cite{kemppainen2016nested,zhan2021sle} (see also~\cite{werner2008conformally,benoist2016sle} for the special cases \( c = 0, -2 \)).
We will use $\mu_\D^0$ and $\mu_\C^0$ to denote $\mu_\D$ and $\mu_\C$ restricted to simple loops surrounding $0$, respectively. 
For a simple loop $\ell\subset\C$, write $\|\ell\|_\infty:=\max_{z\in\ell}|z|$. 
From scaling invariance and additivity, it is straightforward that for any MKS measure $\mu_\C$, there exists a constant $\lambda_0$ such that for any $a>b>0$, 
\begin{equation}\label{eq:lambda_0}
\mu_\C^0[\|\ell\|_\infty\in[a,b)]=\lambda_0\log\frac{b}{a}.
\end{equation}
See \cite[Lemma~3.5]{cg25} for a detailed derivation.

The main result in this paper is to express the $\mu_\D^0$-mass of loops that are not contained in some domain $U$ by quantities associated with the Brownian loop soup.
Suppose $U\subset\D$ is simply connected and contains the origin. Let $\mathcal{L}_\D$ be a Brownian loop soup on $\D$ of intensity $\frac c2$. 
Throughout this paper, we will use $\bP$ and $\bE$ to denote the probability measure and the expectation with respect to $\mathcal{L}_\D$. Denote by $\mathcal{C}_{\partial U}$ the union of 
$\partial U$ and all loop soup clusters in $\mathcal{L}_\D$ that intersects $\partial U$. Let $U_\infty$ be the connected component of $\D\setminus\mathcal{C}_{\partial U}$ that contains the origin. Let $\Phi_{U,\infty}$ be the conformal map from $U_\infty$ to $\D$ with $\Phi_{U,\infty}(0)=0$ and $\Phi_{U,\infty}'(0)>0$. We then have
 
\begin{theorem}\label{thm:limit}
    Let $c\in(0,1]$. Let $\mu_\C$ be an MKS measure and $\mu_\D$ be defined through~\eqref{eq:mks}. Let $\lambda_0$ be the constant associated with $\mu_\C$ as in \eqref{eq:lambda_0}. Then for all $U$ as above, we have
    \begin{equation}\label{eq:D-limit}
    \begin{aligned}
        \mu_\D^0[\ell\not\subset U]=\ &\lambda_0\left(1-\frac{c}{2}\right)^{-1}\lim_{\alpha_0\downarrow0}\varlimsup_{\varepsilon\to0}\Big\{|\log\varepsilon|^{1-\frac{c}{2}}\bP\left[\Phi_{U,\infty}'(0)>\varepsilon^{-\alpha_0}\right]\\
        &\hspace{4cm}-\bE\left[\left|\log(\Phi_{U,\infty}'(0)\varepsilon)\right|^{1-\frac{c}{2}};\varepsilon^{-\alpha_0}<\Phi_{U,\infty}'(0)<\varepsilon^{\alpha_0-1}\right]\Big\}.
    \end{aligned}
    \end{equation}
    Moreover, \eqref{eq:D-limit} also holds if $\varlimsup_{\varepsilon\to0}$ is replaced by $\varliminf_{\varepsilon\to0}$.
\end{theorem}

The existence of the above limit as $\eps\to 0$ remains unknown. However, the expression \eqref{eq:D-limit} is sufficient for all our applications.
First, Theorem~\ref{thm:limit} indeed characterizes $\mu_\D$; 
see e.g.~\cite[Page 146]{werner2008conformally}.
Hence, it provides an alternate proof of uniqueness of the MKS meaure for $c\in(0,1]$, in addition to ~\cite{baverez2024cft,cg25}.

We now recall the notion of polar sets for clusters, introduced in \cite{jego2023crossing}.
For $A\subset \D$, $A$ is called polar for the clusters of $\cL_\D$ if $A$ is hit by the \emph{closure} of a cluster in $\cL_\D$ with positive probability (analogous to the notion of polar sets for Brownian motions). The following result follows from Theorem~\ref{thm:limit} immediately.

\begin{corollary}\label{cor:polar}
If $\D\setminus U$ is polar for the clusters of $\cL_\D$, then $\mu_\D^0[\ell\not\subset U]=0$.
\end{corollary}

\begin{remark}\label{rmk:polar1}
We believe that the opposite direction is also true, that is, if $\mu_\D^0[\ell\not\subset U]=0$, then $\D\setminus U$ is polar for the clusters of $\cL_\D$. But this is less obvious from \eqref{eq:D-limit}, and we leave it to the interested reader. 
\end{remark}

We next turn to the crossing probability.
For disjoint sets $A$ and $B$, we use $A\tto B$ to denote the event that there is a cluster in $\cL_\D$ intersecting both $A$ and $B$. In \cite[Theorem 1.2]{jego2023crossing}, the authors showed that the crossing probability of loop-soup clusters has the following estimate 
\begin{equation}\label{eq:o1}
    \bP\Big( \frac12\partial\D\tto \eps\D \Big) = |\log\varepsilon|^{-1+\frac{c}{2}+o(1)} \quad \text{ as }\  \eps\rightarrow 0.
\end{equation}
Note that the crossing exponent $(1-\frac{c}{2})$ also appeared in Theorem~\ref{thm:limit}. In a rather unexpected way, we obtain the crossing exponent independently as a by-product of the proof of Theorem~\ref{thm:limit}, and more importantly, we obtain the up-to-constants estimate below.
\begin{theorem}\label{thm:dist-tail}
Let $c\in(0,1]$.
    For any simply connected domain $U\subset\D$ that contains the origin, there is a constant $C_1>0$ depending on $U$ such that for all $\eps>0$,
    \begin{equation}\label{eq:dist-tail}
    \bP\Big( \partial U\tto \eps\D \Big) \le C_1\, |\log\varepsilon|^{-1+\frac{c}{2}}.
    \end{equation} 
    Moreover, if $\mu_\D^0[\ell\not\subset U]>0$, then we have the following lower bound for some constant $C_2>0$,
    \begin{equation}\label{eq:dist-tail2}
     \bP\Big( \partial U\tto \eps\D \Big)
    \ge C_2\, |\log\varepsilon|^{-1+\frac{c}{2}}.
    \end{equation} 
    In particular, we can improve \eqref{eq:o1} to the following up-to-constants estimate
    \begin{equation}\label{eq:o12}
    C_2\, |\log\varepsilon|^{-1+\frac{c}{2}} \le 
    \bP\Big( \frac12\partial\D\tto \eps\D \Big) \le C_1\, |\log\varepsilon|^{-1+\frac{c}{2}}.
\end{equation}
\end{theorem}

\begin{remark}
If we assume the sharp asymptotic for the crossing probability in~\eqref{eq:dist-tail2}, that is, 
\begin{equation}\label{eq:sharp}
\bP\Big( \partial U\tto \eps\D \Big)= C_U\, |\log\varepsilon|^{-1+\frac{c}{2}}(1+o(1)) \quad {\rm as}\ \varepsilon\to0,
\end{equation}
then Theorem~\ref{thm:limit} can provide an explicit expression for the constant $C_U$. 
Concretely, by Koebe's 1/4 theorem, \eqref{eq:sharp} implies that $\bP[\Phi_{U,\infty}'(0)>\varepsilon^{-1}]=C_U\, |\log\varepsilon|^{-1+\frac{c}{2}}(1+o(1))$.  Plugging this back into~\eqref{eq:D-limit}, some simple computations give
\begin{equation}\label{eq:const}
C_U=\frac{\sin\frac{\pi c}{2}}{\lambda_0 \pi}\, \mu_\D^0[\ell\not\subset U],
\end{equation}
establishing an equation between $C_U$ and $\mu_\D^0[\ell\not\subset U]$.

\end{remark}

\begin{remark}
In fact, we originally studied MKS measures on the disk, 
and completed this manuscript in January 2025.
However, we later realized that the disk formula in Theorem~\ref{thm:limit} 
can be simplified in the whole-plane, which led to our first result 
regarding uniqueness in the form of~\cite{cg25}.
Since our original consideration on the disk also yields 
additional information on the crossing probability~\eqref{eq:o12},
we believe it is of independent interest and decided to write it down here.
We carried out this work independently of Enguehard~\cite{enguehard26}, who recently obtained the estimate~\eqref{eq:o12} together with other interesting results.
Moreover, Cai, Liu, Qian, Sun and Wu~\cite{clqsw} also obtained~\eqref{eq:o12}
by different methods.
\end{remark}

\medskip
\noindent\textbf{Organization of the paper.}
We prove Theorem~\ref{thm:limit} in Section~\ref{sec:limit}. Then, we use it to prove Corollary~\ref{cor:polar} and Theorems~\ref{thm:dist-tail} in Section~\ref{sec:proof-utc}.

\medskip
\noindent\textbf{Acknowledgments.} 
Y.G. thanks Pierre Nolin and Wei Qian for helpful discussions 
regarding the problem of improving the estimate of the crossing probability of the Brownian loop soup.

\medskip
\noindent\textbf{AI declaration.} 
The original manuscript was completed in January 2025, and no AI was used.

\section{MKS measures on the unit disk}\label{sec:limit}
This section is dedicated to the proof of Theorem~\ref{thm:limit}.

\subsection{Proof of Theorem~\ref{thm:limit}}\label{subsec:limit}
In this subsection, we collect the key ingredients that are used to prove Theorem~\ref{thm:limit}. We leave the proof of some ingredients, namely Propositions~\ref{prop:f2}, ~\ref{prop:f1} and \ref{prop:f3}, to later subsections.   

The first step is to express certain mass of the MKS measure as quantities involving loop soups. The following results are analogous to \cite[Proposition~3.3 and Lemma~3.12]{cg25}. Recall the definition of $\Phi_{U,\infty}$ just above Theorem~\ref{thm:limit}.

\begin{proposition}\label{prop:loop-intersecting}
    For any $0<\eps<1$, we have $\mu_\D^0[\ell\not\subset \eps\D]<\infty$. Furthermore, for any simply connected domain $U\subset\D$ containing the origin, we have
    \begin{equation}\label{eq:eDU}
    \mu_\D^0[\ell\not\subset\eps\D,\ell\subset U]=\bE\otimes\mu_\D^0[\ell\not\subset\Phi_{U,\infty}(\varepsilon\D)],
    \end{equation}
    and therefore,
    \begin{equation}\label{eq:lnU}
        \mu_\D^0[\ell\not\subset U]=\lim_{\varepsilon\to0}\bE\otimes\mu_\D^0[\ell\subset\Phi_{U,\infty}(\varepsilon\D)\setminus(\varepsilon\D)].
    \end{equation}
\end{proposition}
\begin{proof}
    We first show $\mu_\D^0[\ell\not\subset \eps\D]<\infty$. For this, we need to use a recursion formula \eqref{eq:rec-loop2} derived below. Note that by the restriction property \eqref{eq:mks}, we get that for any $U\subset\D$,
    \begin{equation}\label{eq:mks1}
    \frac{d\mu^0_{U}}{d\mu^0_\D}(\ell) = \mathbf{1}_{\ell \subset U} \exp\left(\frac{c}{2} \Lambda_{\D}(\ell, \partial U)\right).
    \end{equation}
    Let $U_0:=U$, and for any $n\ge 0$, let $U_{n+1}\subset U_n$ be the connected component containing $0$ of the complement of the union of $\partial U_n$ and all loops in $\mathcal{L}_\D$ that intersect $\partial U_n$. Using \eqref{eq:mks1}, we obtain that
    \begin{align}\label{eq:rec-loop1}
		\mu_\D^0[\ell\not\subset \eps\D,\ell\subset U]=\mu_U^0\Big[{\bf 1}_{\ell\not\subset  \eps\D} \exp\Big(-\frac{c}{2}\Lambda_\D(\ell,\partial U)\Big)\Big]
		=\bE\otimes\mu_U^0[\ell\not\subset \eps\D,\ell\subset U_1].
    \end{align}  
    Below, let $\Phi_{U,n}$ be the conformal map from $U_n$ to $\D$ such that $\Phi_{U,n}(0)=0$ and $\Phi'_{U,n}(0)>0$. 
    Iterating \eqref{eq:rec-loop1}, we conclude that for all $n$, 
	\begin{align}\label{eq:rec-loop2}
		\mu_\D^0[\ell\not\subset \eps\D,\ell\subset U]=\bE\otimes\mu_{U_n}^0[\ell\not\subset \eps\D,\ell\subset U_{n+1}]=\bE\otimes\mu_{\D}^0[\ell\not\subset \Phi_{U,n}( \eps\D),\ell\subset \Phi_{U,n}(U_{n+1})],
	\end{align}
	where we used the conformal invariance of MKS measures.
    Furthermore, 
	Using \cite[Lemma~2.2]{cg25} and the inversion symmetry of the Brownian loop soup, we have $U_n\to U_\infty$ in Hausdorff distance, and $\Phi_{U,n}^{-1}\to \Phi_{U,\infty}^{-1}$ in the locally uniform topology. In particular, we have
	\begin{align}\label{eq:rec-loop5}
		{\bf 1}_{\ell\not\subset \Phi_{U,n}( \eps\D),\ell\subset \Phi_{U,n}(U_{n+1})}\to{\bf 1}_{\ell\not\subset \Phi_{U,\infty}( \eps\D)},\quad\bE\otimes\mu_{\D}^0-{\rm a.e.} 
	\end{align}
	By Fatou's Lemma, taking $n\to\infty$ in \eqref{eq:rec-loop2}, we obtain that
	\begin{align}\label{eq:rec-loop6}
		\bE\otimes\mu_\D^0[\ell\not\subset \Phi_{U,\infty}(\eps\D)]\le \mu_\D^0[\ell\not\subset \eps\D,\ell\subset U]<\infty.
	\end{align}
    We consider the case $U=\frac12\D$ for the moment, and note that $(\frac12\D)_\infty\supset\frac{1}{4}\D$ occurs with probability $p_0>0$ under $\bP$. By Schwarz lemma, $(\frac12\D)_\infty\supset\frac{1}{4}\D$ implies that $\Phi_{\frac12\D,\infty}(\eps\D)\subset 4 \eps\D$. Hence, \eqref{eq:rec-loop6} gives that 
    \begin{align}\label{eq:rec-loop4}
	p_0\,\mu_\D^0[\ell\not\subset 4 \eps\D]\le \bE\otimes\mu_\D^0[\ell\not\subset \Phi_{U,\infty}(\eps\D)]<\infty.
    \end{align}
    We obtain the finiteness of $\mu_\D^0[\ell\not\subset \eps\D]$.

    Next, we turn to the proof of \eqref{eq:eDU}. We will use the formula \eqref{eq:rec-loop2}. Since $U_n\subset\D$, by Schwarz lemma again, $r\D\subset f_{D,n}( r\D)$. Hence, we can write \eqref{eq:rec-loop2} as
	\begin{align}\label{eq:rec-loop3}
		\mu_\D^0[\ell\not\subset \eps\D,\ell\subset U]=\bE\otimes\mu_{\D}^0[\ell\not\subset \Phi_{U,n}( \eps\D),\ell\subset \Phi_{U,n}(U_{n+1});\ \ell\not\subset \eps\D].
	\end{align}
	Now we know from~\eqref{eq:rec-loop4} that $\bE\otimes\mu_{\D}^0[\ \cdot\ ;\ \ell\not\subset \eps\D]$ is a finite measure for any fixed $ \eps$.
	Then, taking $n\to\infty$ in \eqref{eq:rec-loop3}, by~\eqref{eq:rec-loop5} and the dominated convergence, we obtain~\eqref{eq:eDU}.

    Finally, \eqref{eq:lnU} follows immediately from~\eqref{eq:eDU} by observing that $\mu_\D^0[\ell\not\subset U]=\lim_{\varepsilon\to0}\big(\mu_\D^0[\ell\not\subset\eps\D]-\mu_\D^0[\ell\not\subset\eps\D, \ell\subset U]\big)$.
\end{proof}

The next step is to analyze the quantity $\bE\otimes\mu_\D^0[\ell\subset\Phi_{U,\infty}(\varepsilon\D)\setminus(\varepsilon\D)]$. This quantity has different behavior according to the order of the derivative $\Phi_{U,\infty}'(0)$. Hence, we split it into three terms as follows. Let $0<\alpha_0<1/2$, which will be sent to $0$ eventually. Define  
\begin{align*}
    F_1(\varepsilon,\alpha_0)&:=\bE\otimes\mu_\D^0[\ell\subset\Phi_{U,\infty}(\varepsilon\D)\setminus(\varepsilon\D),\ \Phi_{U,\infty}'(0)>\varepsilon^{\alpha_0-1}],\\
    F_2(\varepsilon,\alpha_0)&:=\bE\otimes\mu_\D^0[\ell\subset\Phi_{U,\infty}(\varepsilon\D)\setminus(\varepsilon\D),\ \varepsilon^{-\alpha_0}<\Phi_{U,\infty}'(0)<\varepsilon^{\alpha_0-1}],\\
    F_3(\varepsilon,\alpha_0)&:=\bE\otimes\mu_\D^0[\ell\subset\Phi_{U,\infty}(\varepsilon\D)\setminus(\varepsilon\D),\ \Phi_{U,\infty}'(0)<\varepsilon^{-\alpha_0}].
\end{align*}
Then, we can write 
\begin{equation}\label{eq:Fi}
\bE\otimes\mu_\D^0[\ell\subset\Phi_{U,\infty}(\varepsilon\D)\setminus(\varepsilon\D)]=F_1(\varepsilon,\alpha_0)+F_2(\varepsilon,\alpha_0)+F_3(\varepsilon,\alpha_0).
\end{equation}
We deal with $F_i(\varepsilon,\alpha_0)$, $i=1,2,3$, in the following three propositions, respectively. 

\begin{proposition}\label{prop:f2}
Let $H_1(\varepsilon,\alpha_0):=\lambda|\log\varepsilon|^{1-\frac{c}{2}}\,\bP[\Phi_{U,\infty}'(0)>\varepsilon^{\alpha_0-1}]$.
    We have
    $$\lim_{\alpha_0\downarrow0}\varlimsup_{\varepsilon\to0} \big|F_1(\varepsilon,\alpha_0)-H_1(\varepsilon,\alpha_0)\big|=0.$$
\end{proposition}

\begin{proposition}\label{prop:f1}
We have $\lim_{\varepsilon\to0}\big(F_2(\varepsilon,\alpha_0)-H_2(\varepsilon,\alpha_0)\big)=0$, where 
\[
H_2(\varepsilon,\alpha_0):=\lambda\bE\left[|\log\varepsilon|^{1-\frac{c}{2}}-|\log(\Phi_{U,\infty}'(0)\varepsilon)|^{1-\frac{c}{2}};\ \varepsilon^{-\alpha_0}<\Phi_{U,\infty}'(0)<\varepsilon^{\alpha_0-1}\right].
\]
\end{proposition}

\begin{proposition}\label{prop:f3}
    It holds that $\lim_{\alpha_0\downarrow0}\varlimsup_{\varepsilon\to0} F_3(\varepsilon,\alpha_0)=0$.
\end{proposition}

Finally, we complete the proof of Theorem~\ref{thm:limit} by combining the above results.

\begin{proof}[Proof of Theorem~\ref{thm:limit}]
Using \eqref{eq:Fi}, we have
\begin{align*}
    \mu_\D^0(\ell\not\subset U)&=\lim_{\varepsilon\to0}\big[F_1(\varepsilon,\alpha_0)+F_2(\varepsilon,\alpha_0)+F_3(\varepsilon,\alpha_0)\big] & \text{(by Proposition~\ref{prop:loop-intersecting})}\\
    &=\lim_{\varepsilon\to0}\big[F_1(\varepsilon,\alpha_0)+H_2(\varepsilon,\alpha_0)+F_3(\varepsilon,\alpha_0)\big]  & \text{(by Proposition~\ref{prop:f1})}.
\end{align*}
Moreover,
\begin{align*} \varlimsup_{\varepsilon\to0}\left[H_1(\varepsilon,\alpha_0)+H_2(\varepsilon,\alpha_0)\right]=&\lim_{\varepsilon\to0}\left[F_1(\varepsilon,\alpha_0)+H_2(\varepsilon,\alpha_0)+F_3(\varepsilon,\alpha_0)\right]\\&+\varlimsup_{\varepsilon\to0}\left[H_1(\varepsilon,\alpha_0)-F_1(\varepsilon,\alpha_0)-F_3(\varepsilon,\alpha_0)\right] 
\end{align*}
By Propositions~\ref{prop:f2} and~\ref{prop:f3}, the second term on the right-hand side vanishes as $\alpha_0\downarrow0$. Then,
\begin{align*}
&\mu_\D^0(\ell\not\subset U)\\
=\ &\lim_{\alpha_0\downarrow0}\varlimsup_{\varepsilon\to0}\left[H_1(\varepsilon,\alpha_0)+H_2(\varepsilon,\alpha_0)\right]\\
=\ &\lambda\lim_{\alpha_0\downarrow0}\varlimsup_{\varepsilon\to0}\left\{|\log\varepsilon|^{1-\frac{c}{2}}\bP\left[\Phi_{U,\infty}'(0)>\varepsilon^{-\alpha_0}\right]-\bE\left[\left|\log(\Phi_{U,\infty}'(0)\varepsilon)\right|^{1-\frac{c}{2}};\varepsilon^{-\alpha_0}<\Phi_{U,\infty}'(0)<\varepsilon^{\alpha_0-1}\right]\right\},
\end{align*}
as desired.
\end{proof}

\subsection{Estimates on the total mass}
In this subsection, we provide various estimates on the total mass  of loops surrounding $0$ with $\|\ell\|_\infty$ in some interval. These estimates will be used repeatedly in later subsections.

\begin{lemma}\label{lem:monotonicity}
    For all $a<b<k b<1$, we have $\mu_\D^0(\|\ell\|_\infty\in[a,b))\le\mu_\D^0(\|\ell\|_\infty\in[k a,k b))$. 
\end{lemma}
\begin{proof}
Since $\Lambda^*(\ell,\S^1)\le\Lambda^*(\ell,\frac{1}{k}\S^1)$ for any $\ell\subset\frac{1}{k}\D$ surrounding $0$ and $k>1$, we have $\mu_\D^0(\|\ell\|_\infty\in[a,b))\le\mu_{\frac{1}{k}\D}^0(\|\ell\|_\infty\in[a,b))$.
    By the conformal invariance of $\mu_D$, we have $\mu_{\frac{1}{k}\D}^0(\|\ell\|_\infty\in[a,b))=\mu_\D^0(\|\ell\|_\infty\in[k a,k b))$. This completes the proof.
\end{proof}

\begin{lemma}\label{lem:stolz}
    Let $F:[0,\infty)\to[0,\infty)$ non-decreasing such that for any $h>0$, $\lim_{x\to\infty}\frac{F(x+h)-F(x)}{x^\alpha}=b h$ for $\alpha>-1$ and some constant $b\in\R$. Then $\lim_{x\to\infty}\frac{F(x)}{x^{1+\alpha}}=\frac{b}{1+\alpha}$.
\end{lemma}
\begin{proof}
    By Stolz theorem, $\lim_{n\to\infty}\frac{F(n+1)-F(n)}{n^\alpha}=b$ implies $\lim_{n\to\infty}\frac{F(n)}{n^{1+\alpha}}=\frac{b}{1+\alpha}$. The lemma then follows from the monotonicity of $F$.
\end{proof}

\begin{lemma}\label{lem:mass}
    We have $\mu_\D^0(\|\ell\|_\infty\in[a\varepsilon,b\varepsilon))=\lambda_0\log\frac{b}{a}|\log\varepsilon|^{-\frac{c}{2}}(1+o(1))$ as $\varepsilon\to0$. Thus, $\mu_\D^0(\|\ell\|_\infty\in[\varepsilon,1))=\lambda|\log\varepsilon|^{1-\frac{c}{2}}(1+o(1))$ for $\lambda=\lambda_0(1-\frac{c}{2})^{-1}$.
\end{lemma}
\begin{proof}
    By \cite[Page 385]{zhan2021sle}, $\mu_\C^0=\lim_{\varepsilon\to0}|\log\varepsilon|^{\frac{c}{2}}\mu_{\varepsilon\D^*}^0$ in the weak topology. Therefore,
    \[
    |\log\varepsilon|^{\frac{c}{2}}\mu_\D^0(\|\ell\|_\infty\in[a\varepsilon,b\varepsilon))=\log\varepsilon|^{\frac{c}{2}}\mu_{\varepsilon\D^*}^0(\|\ell\|_\infty\in[1/b,1/a))\to\mu_\C^0(\|\ell\|_\infty\in[1/b,1/a))=\lambda_0\log\frac{b}{a}
    \]
    as $\varepsilon\to0$ by~\eqref{eq:lambda_0}; the first equality is due to the conformal invariance of $(\mu_D)_{D\subset\C}$ under $z\mapsto\frac{\varepsilon}{z}$.
    For the second claim, let $F(x)=\mu_\D^0(\|\ell\|_\infty\in[e^{-x},1))$. Then $\lim_{x\to\infty}\frac{F(x+h)-F(x)}{x^{-\frac{c}{2}}}=\lambda_0 h$ for $h>0$. By Lemma~\ref{lem:stolz}, the result follows.
\end{proof}

Lemma~\ref{lem:mass} immediately gives the following.
\begin{corollary}\label{cor:mass}
For any $\alpha\in[0,1]$, we have
\[\lim_{\varepsilon\to0}\frac{\mu_\D^0(\|\ell\|_\infty\in[\varepsilon,\varepsilon^\alpha))}{|\log\varepsilon|^{1-\frac{c}{2}}}=(1-\alpha^{1-\frac{c}{2}})\lambda.\]
Furthermore, fix any $0<\alpha_0<\frac{1}{2}$. Then for all $\alpha\in[\alpha_0,1-\alpha_0]$, there are $0<c(\varepsilon)\le 1\le C(\varepsilon)$ (depending on $\alpha_0$) such that $c(\varepsilon),C(\varepsilon)\to 1$  as $\varepsilon\to0$, and
\[
c(\varepsilon)(1-\alpha^{1-\frac{c}{2}})\lambda|\log\varepsilon|^{1-\frac{c}{2}}\le\mu_\D^0(\|\ell\|_\infty\in[\varepsilon,\varepsilon^\alpha))\le C(\varepsilon)(1-\alpha^{1-\frac{c}{2}})\lambda |\log\varepsilon|^{1-\frac{c}{2}}.
\]
\end{corollary}

We also need a slightly different version of Lemma~\ref{lem:mass}.
\begin{lemma}\label{lem:mass-scale}
    Let $\beta\in[0,\frac{1}{2}]$. Then there is $o_\varepsilon(1),o_\beta(1)$ only depending on $\varepsilon,\beta$, such that
    \begin{equation*}
        \mu_\D^0(\|\ell\|_\infty\in[\varepsilon,a\varepsilon))=\lambda_0\log a|\log\varepsilon|^{-\frac{c}{2}}(1+o_\varepsilon(1))(1+o_\beta(1))
    \end{equation*}
     uniformly for all $1\le a\le \varepsilon^{-\beta}$.
\end{lemma}
\begin{proof}
    By~\eqref{eq:lambda_0}, $\mu_\C^0(\|\ell\|_\infty\in[\varepsilon,a\varepsilon))=\lambda_0\log a$. For any $\ell$ such that $\|\ell\|_\infty\in[\varepsilon,a\varepsilon)$, the capacity of the domain surrounded by $\ell$ is bounded below and above by $\log\frac{\varepsilon}{4}$ and $(1-\beta)\log\varepsilon$ (see e.g. \cite[Remark 2.8]{field2013reversed}). Then by \cite[Proposition 3.3]{field2013reversed},
    $$ -\log|(1-\beta)\log\varepsilon|+o_\varepsilon(1)\ge\Lambda^*(\ell,\S^1)\ge -\log|\log\varepsilon|+o_\varepsilon(1),$$
    where $o_\varepsilon(1)$ does not depend on $\beta\in[0,\frac{1}{2}]$.
    The result then follows from $\frac{d\mu_\D^0}{d\mu_\C^0}(\cdot)=\exp(\frac{c}{2}\Lambda^*(\cdot,\S^1))$.
\end{proof}

\subsection{Proof of Proposition~\ref{prop:f2}}
We start with the following lemma, which gives an upper bound on the tail of $\Phi_{U,\infty}'(0)$. In fact, this will imply the upper bound of Theorem~\ref{thm:dist-tail} immediately, which is deferred to Section~\ref{sec:proof-utc}.

\begin{lemma}\label{lem:tail}
     For all $U$, there exists a constant $C=C(U)$ such that for all $\eps>0$,
    \begin{equation}\label{eq:tail}
    \bP[\Phi_{U,\infty}'(0)>\varepsilon^{-1}] \le C\, |\log\varepsilon|^{\frac{c}{2}-1}.
    \end{equation} 
\end{lemma}
\begin{proof}
Note that there exist non-trivial MKS measures that satisfy Definition~\ref{def:MKS}. We let $\mu_\D^0$ be any such one, and hence  $\mu_\D^0(\ell\not\subset U)<\infty$.
By Proposition~\ref{prop:loop-intersecting}, there are constants $C$ and $\delta<\frac{1}{100}$ such that for all $\eps<\delta$,
\begin{equation}\label{eq:Emu}
    \bE\otimes\mu_\D^0[\ell\subset\Phi_{U,\infty}(\varepsilon\D)\setminus(\varepsilon\D)]\le C.
\end{equation}
By choosing $C$ sufficiently large, we can make \eqref{eq:tail} hold for all $\eps\ge\delta$. Hence, we assume $\eps<\delta$ below.

Now, we consider the event $\Phi_{U,\infty}'(0)>\varepsilon^{-1}$, which implies $\Phi_{U,\infty}(\varepsilon\D)\supset\frac{1}{100}\D$ by \cite[Corollary~3.25]{lawler2008conformally}.
Therefore, we have
\begin{align*}
    C\ge\ &\bE\otimes\mu_\D^0[\ell\subset\Phi_{U,\infty}(\varepsilon\D)\setminus(\varepsilon\D),\ \Phi_{U,\infty}'(0)>\varepsilon^{-1}] & \text{(by \eqref{eq:Emu})}
    \\
         \ge\ & \mu_\D^0\big[\|\ell\|_\infty\in[\varepsilon,\frac{1}{100})\big]\,\bP[\Phi_{U,\infty}'(0)>\varepsilon^{-1}]\\
         \gtrsim \ & |\log\varepsilon|^{1-\frac{c}{2}}\,\bP[\Phi_{U,\infty}'(0)>\varepsilon^{-1}] & \text{(by Lemma~\ref{lem:mass}).}
\end{align*}
This concludes the proof.
\end{proof}

Next, we control the total mass of loops when $\ell$ is not contained in $\Phi_{U,\infty}(\varepsilon\D)$ while the derivative is large.
\begin{lemma}\label{lem:change2}
We have
$$\lim_{\alpha_0\downarrow0}\sup_{\varepsilon}\bE\otimes\mu_\D^0[\ell\not\subset\Phi_{U,\infty}(\varepsilon\D), \Phi_{U,\infty}'(0)>\varepsilon^{\alpha_0-1}]=0.$$
\end{lemma}
\begin{proof}
    By \cite[Corollary 3.25]{lawler2008conformally}, when $\Phi_{U,\infty}'(0)>\varepsilon^{\alpha_0-1}$, we have $\|\Phi_{U,\infty}(\varepsilon\S^1)\|_\infty>\frac{1}{100}\varepsilon^{\alpha_0}$. Then, $\ell\not\subset\Phi_{U,\infty}(\varepsilon\D)$ implies that $\|\ell\|_\infty>\frac{1}{100}\varepsilon^{\alpha_0}$. Hence, 
    \begin{align*}
\bE\otimes\mu_\D^0[\ell\not\subset\Phi_{U,\infty}(\varepsilon\D), \Phi_{U,\infty}'(0)>\varepsilon^{\alpha_0-1}] \le\  &\mu_\D^0[\|\ell\|_\infty\in[\frac{1}{100}\varepsilon^{\alpha_0},1)]\,\bP[\Phi_{U,\infty}'(0)>\varepsilon^{\alpha_0-1}]\\
\lesssim\  & \alpha_0^{1-\frac{c}{2}}|\log\varepsilon|^{1-\frac{c}{2}}\,\bP[\Phi_{U,\infty}'(0)>\varepsilon^{\alpha_0-1}]  \quad\quad\text{(by Lemma~\ref{lem:mass})}\\
\lesssim\  & \alpha_0^{1-\frac{c}{2}} (1-\alpha_0)^{\frac c2-1}   \quad\quad\quad\quad\quad\quad\quad\quad\quad\ \text{(by Lemma~\ref{lem:tail})}.
    \end{align*}
The result follows immediately.
\end{proof}

\begin{proof}[Proof of Proposition~\ref{prop:f2}]
Let $G_1(\varepsilon,\alpha_0):=\bE\otimes\mu_\D^0\big[\|\ell\|_\infty\in[\varepsilon,1), \Phi_{U,\infty}'(0)>\varepsilon^{\alpha_0-1}\big]$.
Then, we can write
\begin{equation}\label{eq:F1G1}
F_1(\varepsilon,\alpha_0)= G_1(\varepsilon,\alpha_0)
- \bE\otimes\mu_\D^0[\ell\not\subset\Phi_{U,\infty}(\varepsilon\D), \Phi_{U,\infty}'(0)>\varepsilon^{\alpha_0-1}].
\end{equation}
For any $\alpha_0>0$, as $\eps\to0$, we have
\begin{align*}
    G_1(\varepsilon,\alpha_0)-H_1(\varepsilon,\alpha_0)
    =\ &\big(\mu_\D^0\big[\|\ell\|_\infty\in[\varepsilon,1)\big] - \lambda|\log\varepsilon|^{1-\frac{c}{2}}\big)\,\bP[\Phi_{U,\infty}'(0)>\varepsilon^{\alpha_0-1}]\\
    =\ &o_{\eps}(1)\, \lambda|\log\varepsilon|^{1-\frac{c}{2}}\,\bP[\Phi_{U,\infty}'(0)>\varepsilon^{\alpha_0-1}] & \text{(by Lemma~\ref{lem:mass})}\\
    =\ &o_{\eps}(1) & \text{(by Lemma~\ref{lem:tail})}.
\end{align*}
This combined with \eqref{eq:F1G1} gives that 
\[
\lim_{\alpha_0\downarrow0}\varlimsup_{\varepsilon\to0} \big|F_1(\varepsilon,\alpha_0)-H_1(\varepsilon,\alpha_0)\big|\le\lim_{\alpha_0\downarrow0}\varlimsup_{\varepsilon\to0}\bE\otimes\mu_\D^0[\ell\not\subset\Phi_{U,\infty}(\varepsilon\D), \Phi_{U,\infty}'(0)>\varepsilon^{\alpha_0-1}].
\]
We finish the proof by using Lemma~\ref{lem:change2}. 
\end{proof}

\subsection{Proof of Proposition~\ref{prop:f1}}
We will approximate both $F_2(\varepsilon,\alpha_0)$ and $H_2(\varepsilon,\alpha_0)$ by an  intermediate quantity defined below:
\[
G_2(\varepsilon,\alpha_0):=\bE\otimes\mu_\D^0[\|\ell\|_\infty\in[\varepsilon,\Phi_{U,\infty}'(0)\varepsilon),\ \varepsilon^{-\alpha_0}<\Phi_{U,\infty}'(0)<\varepsilon^{\alpha_0-1}].
\]
We first show that the difference between  $F_2(\varepsilon,\alpha_0)$ and $G_2(\varepsilon,\alpha_0)$ tends to $0$ as $\eps\to0$.
We include the following technical lemma to control the distortion of conformal maps from~\cite[Lemma~3.13]{cg25}. 
\begin{lemma}\label{lem:distortion2}
	Let $D\subset\D$ be a simply connected domain containing $0$. Let $f:D\to\D$ be conformal with $f(0)=0$ and $f'(0)>0$. Suppose $\eps,\beta \in (0,1)$ are such that $\eps^{1-\beta}\le \frac{1}{16}$ and $f'(0)<\eps^{-\beta}$. Then there is a universal constant $C>0$ such that for any $z\in\varepsilon\S^1$,
	\[
	f'(0)\varepsilon(1-C\varepsilon^{1-\beta})\le|f(z)|\le f'(0)\varepsilon(1+C\varepsilon^{1-\beta}).
	\]
\end{lemma}

\begin{lemma}\label{lem:f1g1}
 We have $\lim_{\varepsilon\to0}\big(F_2(\varepsilon,\alpha_0)-G_2(\varepsilon,\alpha_0)\big)=0$.
\end{lemma}
\begin{proof}
If $\Phi_{U,\infty}'(0)<\varepsilon^{\alpha_0-1}$, by Lemma~\ref{lem:distortion2}, we have
\[
\Phi_{U,\infty}(\varepsilon\S^1)\subset\{z:\Phi_{U,\infty}'(0)\varepsilon(1-C\varepsilon^{\alpha_0})\le|z|\le\Phi_{U,\infty}'(0)\varepsilon(1+C\varepsilon^{\alpha_0})\}.
\]
Therefore,
\begin{align*}
    &\big|F_2(\varepsilon,\alpha_0)-G_2(\varepsilon,\alpha_0)\big| \\
    \le\  & \bE\otimes\mu_\D^0[\|\ell\|_\infty\in[\Phi_{U,\infty}'(0)\varepsilon(1-C\varepsilon^{\alpha_0}),\Phi_{U,\infty}'(0)\varepsilon(1+C\varepsilon^{\alpha_0})),\  \varepsilon^{-\alpha_0}<\Phi_{U,\infty}'(0)<\varepsilon^{\alpha_0-1}] \\
    \le\  & \mu_\D^0[\|\ell\|_\infty\in[\varepsilon^{\alpha_0}(1-C\varepsilon^{\alpha_0}),\varepsilon^{\alpha_0}(1+C\varepsilon^{\alpha_0}))] \hspace{5.2cm} \text{(by Lemma~\ref{lem:monotonicity})}\\
    =\ & o_{\eps}(1) \hspace{11.5cm} \text{(by Lemma~\ref{lem:mass})}.
\end{align*}
This finishes the proof.
\end{proof}

\begin{lemma}\label{lem:g1h1}
 We have $\lim_{\varepsilon\to0}\big(G_2(\varepsilon,\alpha_0)-H_2(\varepsilon,\alpha_0)\big)=0$.
\end{lemma}
\begin{proof}
Let $N$ be a large positive integer. For simplicity, we will assume that $\alpha_0 N$ is also an integer. For any integer $k$ such that $\alpha_0 N\le k\le (1-\alpha_0)N-1$, define the event 
\[
E_{k,N}:=\Big\{\log\Phi_{U,\infty}'(0)\in[\frac{k}{N}|\log\varepsilon|,\frac{k+1}{N}|\log\varepsilon|)\Big\}.
\]
Let $g_{k,N}:=\bE\otimes\mu_\D^0[\|\ell\|_\infty\in[\varepsilon,\Phi_{U,\infty}'(0)\varepsilon),\, E_{k,N}]$; then  $G_2(\varepsilon,\alpha_0)=\sum_{k=\alpha_0 N}^{(1-\alpha_0)N-1}g_{k,N}$.
By Corollary~\ref{cor:mass},
\begin{align*}
c(\varepsilon)(1-(1-\frac{k}{N})^{1-\frac{c}{2}})|\log\varepsilon|^{1-\frac{c}{2}}\lambda\,\bP[E_{k,N}]\le g_{k,N}\le C(\varepsilon)(1-(1-\frac{k+1}{N})^{1-\frac{c}{2}})|\log\varepsilon|^{1-\frac{c}{2}}\lambda\,\bP[E_{k,N}],
\end{align*}
where $c(\varepsilon)\le1\le C(\varepsilon)$ and $C(\varepsilon),c(\varepsilon)\to1$ as $\varepsilon\to0$.

We estimate $H_2(\varepsilon,\alpha_0)$ in a similar way. First, let $h_{k,N}:=\lambda\bE\big[|\log\varepsilon|^{1-\frac{c}{2}}-|\log(\Phi_{U,\infty}'(0)\varepsilon)|^{1-\frac{c}{2}};\, E_{k,N} \big]$ and hence $H_2(\varepsilon,\alpha_0)=\sum_{k=\alpha_0 N}^{(1-\alpha_0)N-1}h_{k,N}$.
Note that 
\begin{align*}
(1-(1-\frac{k}{N})^{1-\frac{c}{2}})|\log\varepsilon|^{1-\frac{c}{2}}\lambda\,\bP[E_{k,N}]\le h_{k,N}\le (1-(1-\frac{k+1}{N})^{1-\frac{c}{2}})|\log\varepsilon|^{1-\frac{c}{2}}\lambda\,\bP[E_{k,N}].
\end{align*}
Then $|G_2(\varepsilon,\alpha_0)-H_2(\varepsilon,\alpha_0)|\le\sum_{k=\alpha_0 N}^{(1-\alpha_0)N-1}|g_{k,N}-h_{k,N}|$. According to the above, we find
\begin{align*}
|g_{k,N}-h_{k,N}|&\le\bigg(C(\varepsilon)(1-(1-\frac{k+1}{N})^{1-\frac{c}{2}})- c(\varepsilon)(1-(1-\frac{k}{N})^{1-\frac{c}{2}})\bigg)|\log\varepsilon|^{1-\frac{c}{2}}\lambda\,\bP[E_{k,N}]\\
&=c(\varepsilon)\bigg((1-\frac{k}{N})^{1-\frac{c}{2}})-(1-\frac{k+1}{N})^{1-\frac{c}{2}})\bigg)|\log\varepsilon|^{1-\frac{c}{2}}\lambda\,\bP[E_{k,N}]\\
&\quad+(C(\varepsilon)-c(\varepsilon))\big(1-(1-\frac{k+1}{N})^{1-\frac{c}{2}}\big)|\log\varepsilon|^{1-\frac{c}{2}}\lambda\,\bP[E_{k,N}]\\&:=\delta_{k,N}^{(1)}+\delta_{k,N}^{(2)}.
\end{align*}
By $(1-\frac{k}{N})^{1-\frac{c}{2}}-\left(1-\frac{k+1}{N}\right)^{1-\frac{c}{2}}\le (1-\frac c2)\alpha_0^{-\frac c2}N^{-1}$ for all $k\le (1-\alpha_0)N-1$, we have 
$$\sum_{k=\alpha_0 N}^{(1-\alpha_0)N-1}\delta_{k,N}^{(1)}\le\lambda|\log\varepsilon|^{1-\frac{c}{2}} c(\varepsilon) (1-\frac c2)\alpha_0^{-\frac c2}N^{-1},$$
which tends to $0$ as $N\to\infty$.
On the other hand,
$$\sum_{k=\alpha_0 N}^{(1-\alpha_0)N-1}\delta_{k,N}^{(2)}\to  (C(\varepsilon)-c(\varepsilon))H_2(\varepsilon,\alpha_0)$$
as $N\to\infty$. Hence taking $N\to\infty$, we obtain
\begin{equation}\label{eq:h1-estimate}
    |G_2(\varepsilon,\alpha_0)-H_2(\varepsilon,\alpha_0)|\le(C(\varepsilon)-c(\varepsilon))H_2(\varepsilon,\alpha_0).
\end{equation}
Note that $\varlimsup_{\varepsilon\to0}G_2(\varepsilon,\alpha_0)<\infty$ because of $\varlimsup_{\varepsilon\to0}F_2(\varepsilon,\alpha_0)<\infty$ and Lemma~\ref{lem:f1g1}. By \eqref{eq:h1-estimate}, we have $G_2(\varepsilon,\alpha_0)\ge(1-(C(\varepsilon)-c(\varepsilon)))H_2(\varepsilon,\alpha_0)$, and therefore, $\varlimsup_{\varepsilon\to0}H_2(\varepsilon,\alpha_0)<\infty$. Since $\lim_{\eps\to0}(C(\varepsilon)-c(\varepsilon))=0$, we complete the proof of Lemma~\ref{lem:g1h1} by taking $\varepsilon\to0$ in~\eqref{eq:h1-estimate}.
\end{proof}

\begin{proof}[Proof of Proposition~\ref{prop:f1}]
    It follows immediately by combining Lemmas~\ref{lem:f1g1} and~\ref{lem:g1h1}.
\end{proof}

\subsection{Proof of Proposition~\ref{prop:f3}}
Finally, we are in a position to finish
\begin{proof}[Proof of Proposition~\ref{prop:f3}]
    Let $G_3(\varepsilon,\alpha_0):=\bE\otimes\mu_\D^0[\|\ell\|_\infty\in[\varepsilon,\Phi_{U,\infty}'(0)\varepsilon),\ \Phi_{U,\infty}'(0)<\varepsilon^{-\alpha_0}]$. Following the same proof as that of Lemma~\ref{lem:f1g1}, we have 
    \begin{equation}\label{eq:F3G3}
    \lim_{\varepsilon\to0}\big(F_3(\varepsilon,\alpha_0)-G_3(\varepsilon,\alpha_0)\big)=0.
    \end{equation}

    Next, we estimate $G_3(\varepsilon,\alpha_0)$. By Lemma~\ref{lem:mass-scale},
    \begin{align*}
        G_3(\varepsilon,\alpha_0)= \lambda_0|\log\varepsilon|^{-\frac{c}{2}}(1+o_\varepsilon(1))(1+o_{\alpha_0}(1)) \bE[ \log \Phi_{U,\infty}'(0);\, \Phi_{U,\infty}'(0)<\varepsilon^{-\alpha_0} ].
    \end{align*}
    Moreover, letting $\Phi_{U}$ be the conformal map from $U$ to $\D$ with $\Phi_{U}(0)=0$ and $a:=\Phi'_{U}(0)>0$, and using Lemma~\ref{lem:tail}, we have 
    \begin{align*}
    \bE[ \log \Phi_{U,\infty}'(0);\, \Phi_{U,\infty}'(0)<\varepsilon^{-\alpha_0} ]&=\int_a^{\alpha_0|\log\eps|} \bP( \log \Phi_{U,\infty}'(0) > t )\, dt\\
    &\le \int_a^{\alpha_0|\log\eps|} C\, t^{\frac c2-1} \, dt\le C \, \alpha_0^{\frac c2} \,|\log\eps|^{\frac c2}.
    \end{align*}
    It follows that 
    \[
    G_3(\varepsilon,\alpha_0) \le \lambda_0\,C \, \alpha_0^{\frac c2}\, (1+o_\varepsilon(1))\,(1+o_{\alpha_0}(1));
    \]
    thus $\lim_{\alpha_0\downarrow0}\varlimsup_{\varepsilon\to0}G_3(\varepsilon,\alpha_0)=0$.
    Combining with \eqref{eq:F3G3}, we then obtain $\lim_{\alpha_0\downarrow0}\varlimsup_{\varepsilon\to0}F_3(\varepsilon,\alpha_0)=0$, as desired.
\end{proof}

\section{Proof of Corollary~\ref{cor:polar} and Theorem~\ref{thm:dist-tail}}\label{sec:proof-utc}

As an immediate consequence of Theorem~\ref{thm:limit}, we now give 

\begin{proof}[Proof of Corollary~\ref{cor:polar}]
If $\D\setminus U$ is polar for the clusters of $\cL_\D$, then a.s. there is no cluster intersecting $\partial U$. Thus, $\cC_{\partial U}=\partial U$, $U_\infty$ is now a deterministic set given by the connected
component of $\D\setminus\partial U$ that contains the origin, and $\Phi_{U,\infty}$ is also deterministic. Then, it is not hard to check that the right-hand side of~\eqref{eq:D-limit} is equal to $0$. Hence, $\mu_\D^0[\ell\not\subset U]=0$ by Theorem~\ref{thm:limit} and the proof is complete. 
\end{proof}

We next prove Theorem~\ref{thm:dist-tail}. Recall that $U\subset\D$ is any simply connected domain containing the origin.

\begin{proof}[Proof of Theorem~\ref{thm:dist-tail}]
We first show the upper bound \eqref{eq:dist-tail}. If there exists a cluster in $\cL_\D$ that intersects both $\partial U$ and $\eps\D$, then $\dist(0,\partial U_{\infty})\le\eps$, which implies that $\Phi_{U,\infty}'(0)\ge(4\varepsilon)^{-1}$ by Koebe's 1/4 Theorem. Thus, we obtain \eqref{eq:dist-tail} from Lemma~\ref{lem:tail}.
   
Next, we show the lower bound \eqref{eq:dist-tail2}. Note that we have assumed $\mu_\D^0[\ell\not\subset U]>0$. Then, it follows from Theorem~\ref{thm:limit} that for some $\alpha_0>0$, the following liminf
\[
C:=\varliminf_{\varepsilon\to0}|\log\varepsilon|^{1-\frac{c}{2}}\bP\left[\Phi_{U,\infty}'(0)>\varepsilon^{-\alpha_0}\right]
\]
should be either a positive finite constant or $\infty$. However, $C<\infty$ by \eqref{eq:dist-tail}. Hence, we have $\bP\left[\Phi_{U,\infty}'(0)>\varepsilon^{-\alpha_0}\right]\ge C'|\log\varepsilon|^{\frac{c}{2}-1}$ for some positive finite constant $C'$. Since $\Phi'_{U,\infty}(0)>\varepsilon^{-\alpha_0}$ implies $\dist(0,\partial U_\infty)>\frac{1}{4}\varepsilon^{-\alpha_0}$ by Koebe's 1/4 theorem again, we conclude \eqref{eq:dist-tail2}.
\end{proof}

\begingroup
\footnotesize
\newcommand{\etalchar}[1]{$^{#1}$}

\endgroup


\begin{thebibliography}{CLQ{\etalchar{+}}26}

\bibitem[BD16]{benoist2016sle}
St{\'e}phane Benoist and Julien Dub{\'e}dat.
\newblock \href{https://doi.org/10.1214/15-AIHP681}{An SLE$_2$ loop measure}.
\newblock \emph{Ann. Inst. H. Poincar\'e Probab. Statist.}, 52(3):1406--1436, 2016.

\bibitem[BJ24]{baverez2024cft}
Guillaume Baverez and Antoine Jego.
\newblock The CFT of SLE loop measures and the Kontsevich--Suhov conjecture.
\newblock \href{https://arxiv.org/abs/2407.09080}{arXiv:2407.09080}, 2024.

\bibitem[Cai26]{cai2026brownianloopcatcher}
Gefei Cai.
\newblock The Brownian loop-catcher.
\newblock \href{https://arxiv.org/abs/2607.18070}{arXiv:2607.18070}, 2026.

\bibitem[CG26]{cg25}
Gefei Cai and Yifan Gao.
\newblock \href{https://doi.org/10.1214/25-AOP1809}{Uniqueness of generalized conformal restriction measures and Malliavin--Kontsevich--Suhov measures for $c\in(0,1]$}.
\newblock \emph{Ann. Probab.}, 54(4):2149--2172, 2026.

\bibitem[CLQ{\etalchar{+}}26]{clqsw}
Gefei Cai, Jiaqi Liu, Wei Qian, Xin Sun, and Baojun Wu.
\newblock Exact solvability of Brownian loop soup via SLE and LQG.
\newblock In preparation, 2026.

\bibitem[Eng26]{enguehard26}
Julien Enguehard.
\newblock Sharp crossing exponents, truncated percolation, and boundary excursions in the Brownian loop soup.
\newblock \href{https://arxiv.org/abs/2611.35214}{arXiv:2611.35214}, 2026.

\bibitem[FL13]{field2013reversed}
Laurence~S. Field and Gregory~F. Lawler.
\newblock \href{https://doi.org/10.1007/s10955-013-0729-5}{Reversed radial SLE and the Brownian loop measure}.
\newblock \emph{J. Stat. Phys.}, 150(6):1030--1062, 2013.

\bibitem[GQW25]{gordina2025infinitesimal}
Maria Gordina, Wei Qian, and Yilin Wang.
\newblock \href{https://doi.org/10.1016/j.matpur.2025.103669}{Infinitesimal conformal restriction and unitarizing measures for Virasoro algebra}.
\newblock \emph{J. Math. Pures Appl.}, 195:103669, 2025.

\bibitem[JLQ25]{jego2023crossing}
Antoine Jego, Titus Lupu, and Wei Qian.
\newblock \href{https://doi.org/10.1214/25-AOP1762}{Crossing exponent in the Brownian loop soup}.
\newblock \emph{Ann. Probab.}, 53(6):2309--2353, 2025.

\bibitem[KS07]{kontsevich2007malliavin}
Maxim Kontsevich and Yuri Suhov.
\newblock \href{https://doi.org/10.1134/S0081543807030108}{On Malliavin measures, SLE, and CFT}.
\newblock \emph{Proc. Steklov Inst. Math.}, 258(1):100--146, 2007.

\bibitem[KW16]{kemppainen2016nested}
Antti Kemppainen and Wendelin Werner.
\newblock \href{https://doi.org/10.1007/s00440-015-0647-3}{The nested simple conformal loop ensembles in the Riemann sphere}.
\newblock \emph{Probab. Theory Related Fields}, 165(3--4):835--866, 2016.

\bibitem[Law05]{lawler2008conformally}
Gregory~F. Lawler.
\newblock \href{https://doi.org/10.1090/surv/114}{\emph{Conformally invariant processes in the plane}}, volume 114 of
  \emph{Mathematical Surveys and Monographs}.
\newblock American Mathematical Society, Providence, RI, 2005.

\bibitem[LW04]{lawler2004brownian}
Gregory~F. Lawler and Wendelin Werner.
\newblock \href{https://doi.org/10.1007/s00440-003-0319-6}{The Brownian loop soup}.
\newblock \emph{Probab. Theory Related Fields}, 128(4):565--588, 2004.

\bibitem[Wer08]{werner2008conformally}
Wendelin Werner.
\newblock \href{https://doi.org/10.1090/S0894-0347-07-00557-7}{The conformally invariant measure on self-avoiding loops}.
\newblock \emph{J. Amer. Math. Soc.}, 21(1):137--169, 2008.

\bibitem[Xie26]{xie26}
Zhuoyan Xie.
\newblock Uniqueness of generalized conformal restriction measures.
\newblock \href{https://arxiv.org/abs/2611.13809}{arXiv:2611.13809}, 2026.

\bibitem[Zha21]{zhan2021sle}
Dapeng Zhan.
\newblock \href{https://doi.org/10.1007/s00440-020-01011-7}{SLE loop measures}.
\newblock \emph{Probab. Theory Related Fields}, 179(1--2):345--406, 2021.

\end{thebibliography}
\end{document}